\documentclass[11pt]{amsart}
\usepackage[nomath,largesmallcaps]{kpfonts}
\usepackage{eulervm}
\usepackage{amsmath, amsthm, amssymb, amsfonts,calrsfs}
\usepackage{enumitem}
\usepackage{microtype,booktabs,array,needspace}
\usepackage{xcolor}
\usepackage{hyperref}
\usepackage{cleveref}

\hypersetup{
	colorlinks=true,
	linkcolor=blue,
	filecolor=blue,
	citecolor = blue,      
	urlcolor=blue,
}
\usepackage{tikz-cd}
\usepackage{comment}
\usepackage{listings} %lstlisting
\newtheorem{theorem}{Theorem}[section]
\newtheorem{proposition}[theorem]{Proposition}

\newtheorem{lemma}[theorem]{Lemma}
\newtheorem{corollary}[theorem]{Corollary}
\theoremstyle{definition}
\newtheorem{definition}[theorem]{Definition}
\newtheorem{example}[theorem]{Example}
\newtheorem{remark}[theorem]{Remark}

\DeclareMathOperator{\End}{End}
\DeclareMathOperator{\Hom}{Hom}
\DeclareMathOperator{\Ext}{Ext}

\DeclareMathOperator{\St}{St}
\DeclareMathOperator{\Soc}{Soc}

\DeclareMathOperator{\ins}{isoc}

\DeclareMathOperator{\reg}{reg}

\newcommand{\proj}{\operatorname{Proj}}
\newcommand{\m}{\mathfrak m}

\newcommand{\one}{\mathbf 1}
\newcommand{\PP}{\mathbb P}

\newcommand{\uHom}{\underline{\Hom}}
\newcommand{\uEnd}{\underline{\End}}
\newcommand{\uExt}{\underline{\Ext}}
\newcommand{\CB}{\mathrm{CB}}
\newcommand{\doi}[1]{\href{https://doi.org/#1}{\nolinkurl{#1}}}
\newcommand{\arxiv}[1]{\href{https://arxiv.org/abs/#1}{arXiv:\nolinkurl{#1}}}
\title{Endomorphism towers of graded powers, syzygies and points in projective space}
\author{Hailong Dao}  
\address{Department of Mathematics, University of Kansas, Lawrence, KS 66045-7523, USA}
\email{hdao@ku.edu}
\author{Sreehari Suresh-Babu}
\address{Department of Mathematics, University of Kansas, Lawrence, KS 66045-7523, USA}
\email{sreehari@ku.edu}
\date{}
\begin{document}
\begin{abstract}
Let $(R,\m)$ be a one-dimensional standard graded Cohen-Macaulay algebra. We study the chain of  finite endomorphism algebras $A_n=\uEnd_{R}(\m^n)_0$. They serve as convenient bridges between the canonical module of $R$, Betti numbers of $R$ and decomposition behavior of powers of $\m$. Using these connections, we establish new bounds on the Hilbert functions of points in projective space and a conjecture by Levinson-Ullery on the covering dimension of such points. Other applications include alternative proofs and extensions of results by Cavaliere-Rossi-Valla and Eisenbud-Popescu on syzygies of points and by Fouli-Polini-Ulrich on Cayley-Bacharach property, which inspired our project. 
\end{abstract}
\maketitle

\section{Introduction}\label{sec:intro}
The present paper arises from our efforts to understand some interesting and beautiful phenomena linking the numerical and homological invariants of the coordinate ring of a finite set of points in projective space and the relative position of the points. For instance, can the Betti numbers of the coordinate ring decide whether the points lie in a union of linear subspaces with relatively small dimensions? Another famous example is the Cayley-Bacharach theorem and many subsequent generalizations. The literature on these topics is vast, see \cite{green1988some,EisenbudHarris, AST_1993__218__187_0, cavaliere1993green, GKR, kreuzer1994canonical, Quadrics, FouliPoliniUlrich, LU} for some that are close to, and have inspired our work here. We are able to give unified treatment and extensions of a few of these results and also obtain some surprising new ones.  

The key idea is rather simple and can be described quite generally. Let $(R,\m=\oplus_{i>0} R_i)$ be any one-dimensional standard graded Cohen-Macaulay algebra over a field $K$. We carefully analyze the chain of graded endomorphism rings $A_n = \uEnd_{R}(\m^n)_0$. These are Artin graded $K$-algebras. On the one hand, they can be linked to quotients of the graded canonical module $\omega_R$, through the use of standard homological tools. On the other hand, they control how the powers of the maximal ideal $\m^n$ decompose. Combining these ideas immediately gives new insight into the Hilbert functions of $R$ and how  $X=\proj R$ can lie on  schemes of relatively low degree. We have not found sources in the literature on these topics that explicitly emphasize the endomorphism algebra point of view, and one of our main goals here is to convince the readers of the utility of this approach. 

Let us now describe our motivations, thought process  and main results more clearly, using the set-up of points in projective space $\PP_K^r$ over an infinite field $K$ for simplicity. Let $X$ be such a (finite) set of $K$-rational points that spans $\PP_K^r$, $S=K[x_0,\ldots,x_r]$ and $R=S/I_X$ be the coordinate ring of $X$. Again, let $A_n = \uEnd_{R}(\m^n)_0$.  The most interesting corollaries of our approach are:

\begin{theorem}\label{introThm} The following hold:
\begin{enumerate}
    \item (Cavaliere-Rossi-Valla, Eisenbud-Popescu, \autoref{cor:two-spaces}) The graded Betti number $\beta_{r,r+1}^S(R)$ is nonzero if and only if $X$ can be covered by two linear subspaces $U,V$ with $\dim U+\dim V\leq r-1$. 
    \item (Levinson-Ullery Conjecture, \autoref{cor:LU}) Let $d\ge1$ and $q\ge1$. If $X$ satisfies the Cayley-Bacharach condition $\CB(q)$ and $|X|\le(d+1)q+1$, then $X$ lies
on a union of linear subspaces whose sum of dimensions is at most $d$.  
    \item (Bounds on Hilbert functions, \autoref{thm:Hilb}, \autoref{thm:isoclebound}, \autoref{equal_gor}) For all $m,n\geq 0$, the Hilbert function of $X$ satisfies:
    \[
    H_X(m+n) \geq H_X(m) + H_X(n) - \dim_K A_{m+n}.
    \]
    In particular, if $m+n<s$, the smallest integer such as $\beta_{r,r+s}^S(R)\neq 0$, then 
    \[
    H_X(m+n) \geq H_X(m) + H_X(n) - 1.
    \]
    Consequently, $r(s-1)+2\leq |X|$ always. Equality happens only if $R$ is Gorenstein.  
    \item(Points in plane, \autoref{thm:plane}) Assume $r=2$ and $|X|\geq 2$. $X$ satisfies $\CB(q)$ if and only if $A_q=K$ if and only if $\m^q$ is indecomposable. 
\end{enumerate}
\end{theorem}

At this point we wish to comment on how the main characters in this story came together and which ideas were inspired by other works. After \cite{DaoDharLabaLund}, the first author became interested in understanding how algebraic methods can be used to study the combinatorial geometry of points. We first tried to study the result $(1)$ above, whose proofs appear quite mysterious to us (we even made a failed attempt to reprove it in \cite{DaoSLinearCovers}!). The connection between the last Betti numbers and the canonical module is standard, but we then realized that the statement about covering the points with linear subspaces $U,V$ of small total dimension is really saying that $\m$ can be decomposed into the direct sum of two sub-ideals. Thus, it became natural to study the endomorphism algebras $A_n$ and how they connect to the canonical module. We learned about the relationship between the components of the canonical module and the Cayley-Bacharach property from the very interesting paper by  Fouli-Polini-Ulrich \cite{FouliPoliniUlrich}, which influenced the proof of $(2)$ and $(4)$. 
Importantly, a key estimate (\autoref{thm:kneser}) used in the proof of $(3)$ was supplied by results in the coding theory literature \cite{MZ,Rand,LiLiu}, which are perhaps not so familiar to commutative algebraists (these references were suggested to us by ChatGPT). 

Let us finish this introduction with a brief note on organization. In \autoref{sec:tower} we establish general facts about the endomorphism algebras $A_n$. The key ones are: a short exact sequence relating them to quotients of the canonical module (\autoref{thm:canonical}), a corollary on socle degrees in \autoref{cor:isocdeg}, decomposition of $\m^n$ (\autoref{ss:decomp}), and stabilizing algebras (\autoref{ss:stabilizer}, in particular \autoref{prop:AnVn}, which are important for the $K$-rational points situation). 

The main results are proved in \autoref{mainSec}, including all the statements collected in \autoref{introThm} above. Key preparatory results are \autoref{prop:split} and \autoref{thm:linear-cover}. The bounds on Hilbert functions are proved in  \autoref{3.3}, the Cayley-Bacharach results are in \autoref{3.4}. We end the paper with acknowledgments. 

\section{Endomorphism Towers}\label{sec:tower}

We first fix notation and collect a few general facts. Throughout this paper, let $K$ denote a field. Let $S=K[x_0,\ldots, x_r]$ be a standard graded polynomial ring and $\mathfrak n=(x_0,\ldots,x_r)$ be its homogeneous maximal ideal. Let $R$ be a one-dimensional \emph{standard graded} $K$-algebra, $\m= \oplus_{j > 0} R_j$ its homogeneous maximal ideal, and $\omega$ its graded canonical module. We assume $R$ is quotient of $S$. Assume further that $R$ contains a nonzerodivisor of degree one; thus, $R$ is Cohen-Macaulay. 

The \emph{socle} of a graded $R$-module $M$ is $$\Soc(M) = (0:_M \m) = \{x\in M: \m x= 0\}.$$ The \emph{initial socle degree} of $R$ is 
\[
\ins(R) = \min\{j : \beta_{r,r+j}^S(R)\neq 0\}. 
\]
If $\ell\in R_1$ is a nonzerodivisor on $R$, then the initial socle degree of $R$ is precisely the initial degree of $\Soc(R/\ell R)$ \cite[Lemma 1.3]{soclefits}.

Let $T$ be a $K$-algebra and $U,V\subseteq T$ be $K$-subspaces. Let $UV$ denote the $K$-span of all products $uv$, where $u\in U$ and $v\in V$. Let $U^j=U \cdots U$ ($j$ times). The \emph{stabilizer} of $U$ is $\St_T(U)=\{a \in T: aU \subseteq U \}$. Note that $\St_T(U)$ is a $K$-subalgebra of $T$. 

If $M$ and $N$ are graded $R$-modules, let $\uHom_R(M,N)$ denote the graded $R$-module of homogeneous $R$-linear maps of all degrees and let $\uEnd_R(M)=\uHom_R(M,M)$. 

\subsection{Endomorphism algebras as stabilizers}\label{ss:stabilizer}
For $n\geq 0$, consider the $K$-algebra
\begin{equation*}\label{eq:def-An}
 A_n=\uEnd_R(\m^n)_0.
\end{equation*}
% The definition of $A_n$ is intrinsic. For many proofs, however, it is useful to realize all the $A_n$ inside a single finite-dimensional $K$-algebra. 
We are going to realize all the $A_n$ inside a single finite-dimensional $K$-algebra $T$. To this end, fix a nonzerodivisor $\ell\in R_1$. Then $R$ is a finite free module over $K[\ell]$ \cite[Theorem~1.5.17]{BH}. In fact, if $e = e(R)$ denotes the multiplicity of $R$, then $R$ is free of rank $e$. Let $R[\ell^{-1}]$ be the localization of $R$ at $\ell$ and $ T=(R[\ell^{-1}])_0$ be its degree-zero part. Since $R$ is finite free over $K[\ell]$, it follows that $T$ is finite-dimensional over $K$ with $\dim_K T = e$. Set $$V_n=\ell^{-n}{R_n} = \left(\ell^{-n}{\m^n}\right)_0\subseteq T.$$ Then $$
K=V_0\subseteq V_1\subseteq\cdots\subseteq T.$$ Since $R$ is standard graded, it follows that $V_mV_n=V_{m+n}$ for all $m,n\geq 0$. As every element of $T$ belongs to some $V_n$, we have $\cup_nV_n=T$.

\begin{proposition}\label{prop:AnVn} We keep the notation above. Moreover, let $\reg(R)$ denote the Castelnuovo-Mumford regularity of $R$ as a graded $S$-module.
    \begin{enumerate}
        \item $T \cong R/(\ell-1)$ as $K$-algebras. 
        \item $A_n\cong \St_T(V_n)$ is a subalgebra of $T$. Under this identification, $A_n$ is also a subspace of $V_n$. 
        \item $V_n=T$ if and only if $n \geq \reg(R)$. 
        \item $A_n = T$ if and only if $n \geq \reg(R)$. 
    \end{enumerate}
\end{proposition}

\begin{proof}\hfill
    \begin{enumerate}
        \item See \cite[Proposition~1.5.18]{BH}. 
        
        \item Let $\varphi\in A_n$. Since $\ell^n \in R_n$ and $\varphi$ preserves degrees, $\varphi(\ell^n) \in R_n$, so $\varphi(\ell^n)/\ell^n \in V_n$. For $f\in \m^n$, $R$-linearity gives
        \[
        \ell^n\varphi(f)=\varphi(\ell^n f) = f \varphi(\ell^n).
        \]
        Thus $\varphi(f)=(\varphi(\ell^n)/\ell^n)f$ and hence the map $A_n \to V_n$ given by $\varphi \mapsto \varphi(\ell^n)/\ell^n$ is injective. 

        We claim that its image is precisely $\St_T(V_n)$. Note that $\varphi(R_n)=(\varphi(\ell^n)/\ell^n)R_n \subseteq R_n$, or equivalently, $(\varphi(\ell^n)/\ell^n)V_n \subseteq V_n$, so we have $\varphi(\ell^n)/\ell^n \in \St_T(V_n)$. Conversely, suppose $t\in T$ is in the stabilizer of $V_n$. Since $1 \in V_n$, we get $t \in V_n$, so we can write $t=a/\ell^n$ for some $a\in R_n$. Since $(a/\ell^n)R_n \subseteq R_n$, it follows that multiplication by $a/\ell^n$ defines a degree-zero endomorphism $\varphi$ of $\m^n$. Since $\varphi(\ell^n)=(a/\ell^n)\ell^n=a$, we conclude that $t=\varphi(\ell^n)/\ell^n$. The claim follows. 

        \item Since $\ell$ is a nonzerodivisor of degree one, $\reg(R/\ell R)=\reg(R)$ \cite[Corollary~4.11]{eisenbud2006geometry}. Consequently, $n \geq \reg(R)$ if and only if $(R/\ell R)_{n+1}=0$ if and only if $R_{n+1}=\ell R_n$ if and only if $V_{n+1}=V_n$. If $V_{n+1}=V_n$, then $V_j=V_n$ for all $j\geq n$, so $V_n = \cup_j V_j = T$. Conversely, if $V_n=T$, then $V_{n+1}=T$.

        \item If $A_n =T$, then $V_n = T$, so $n \geq \reg(R)$. Conversely, if $n \geq \reg R$, then $V_n = T$, and hence $A_n = \St_T(T)=T$. 
    \end{enumerate}
\end{proof}

\begin{remark}
Under the above identification, we have
\begin{equation*}
 K=A_0\subseteq A_1\subseteq A_2\subseteq\cdots\subseteq T.
\end{equation*}
Indeed, if $a\in A_n$, then $aV_{n+1}=aV_nV_1 \subseteq V_n V_1=V_{n+1}$, so $a\in A_{n+1}$. 
\end{remark}

\begin{example}
Let $R=K[x,y]/(x^2+y^2)$ and $\ell=y$. Note that $\reg R=1$, so $A_0=K$ and $A_n = V_n = T$ for $n \geq 1$. In fact,
\[
A_n = T \cong R/(y-1) \cong K[x]/(x^2+1)
\]
for all $n \geq 1$. 
If the characteristic of $K$ is not equal to $2$, then $A_n \cong K\times K$ when $-1$ is a square,
and a quadratic field extension of $K$ otherwise. In characteristic $2$, it is isomorphic to $K[\varepsilon]/(\varepsilon^2)$. Thus $\dim_KA_n=2$ in all cases,
but the number of factors depends on the field. 
In particular, over $\mathbb R$ there is one factor; after extension to $\mathbb C$ it splits into two. 
\end{example}
\subsection{Idempotents and decompositions of $\m^n$}\label{ss:decomp}
We now explain how a decomposition of $A_n$ induces a decomposition of $\m^n$. Since $A_n$ is a finite-dimensional commutative $K$-algebra (\autoref{prop:AnVn}), it is a product of Artinian local algebras, uniquely up to ordering. Thus we may write
\begin{equation*}
A_n=B_{n,1}\times\cdots\times B_{n,k_n},
\end{equation*}
where each $B_{n,i}$ is Artinian local. 
An idempotent element is said to be \emph{primitive} if it is nonzero and
cannot be expressed as a sum of two nonzero orthogonal idempotents. Since a local ring has only $0$ and $1$ as idempotents, 
the primitive idempotents of $A_n$ are
$e_i=(0,\ldots,1,\ldots,0)$, $1\leq i \leq k_n$.

\begin{proposition}\label{pro:mnDecomp}
For every $n\ge0$,
\begin{equation*}
\m^n=\bigoplus_{i=1}^{k_n}e_i\m^n
\end{equation*}
is the unique decomposition of $\m^n$ into indecomposable graded $R$-submodules, and every decomposition of $\m^n$ into graded $R$-submodules is obtained by grouping these summands. In particular, $\m^n$ is indecomposable as a graded $R$-module if and only if $A_n$ is local.
\end{proposition}
\begin{proof}
Since $\sum_i e_i=1$, every $x\in \m^n$ is the sum
$\sum_i e_i x$, and the orthogonality $e_i e_j=0$ for $i\neq j$
makes this sum direct.
Each $e_i \m^n$ is nonzero and graded. Extending a map on $e_i \m^n$ by zero on the other summands gives
\[
 \uEnd_R(e_i \m^n)_0\cong e_i A_ne_i\cong B_{n,i}.
\]
Since $B_{n,i}$ is local, $e_{i}\m^n$ has no further decomposition as graded $R$-module.

Finally, every graded direct summand of $\m^n$ determines an idempotent in $A_n$ via the corresponding projection. As every idempotent in $A_n$ is the sum of some of the primitive idempotents, 
every graded direct summand of $\m^n$ is a sum of some of the $e_i\m^n$.
This proves the uniqueness of the decomposition as the finest graded decomposition.
\end{proof}

The above decomposition remains the finest even when the grading is forgotten, as the following lemma shows. 
\begin{lemma}\label{lem:graded}
    For every $n\geq 0$, every direct summand of $\m^n$ is graded. In particular, $\m^n$ is indecomposable as an $R$-module if and only if it is indecomposable as a graded $R$-module. 
\end{lemma}
\begin{proof}
    Since $\m^n$ is a finitely generated graded $R$-module, $\End_R(\m^n)$, the endomorphism ring of $\m^n$, coincides with $\uEnd_R(\m^n)$. It is well known that every idempotent element in an $\mathbb N$-graded commutative ring is homogeneous of degree zero. The lemma follows.
\end{proof}

\subsection{Socles and the canonical module} In this subsection, we establish the connection between $A_n$, the ``iterated'' socles of $R/\ell^nR$, and the canonical module $\omega$ of $R$. We begin with the socles. Recall that
\begin{equation*}
 A_n=\left\{\frac f{\ell^n}:f\in R_n,\, fR_n\subseteq\ell^nR_n\right\}.
\end{equation*}
\begin{lemma}\label{l:AnModK} For every $n\geq 0$
\begin{equation*}
 A_n/K\cong
 \left(0:_{R/\ell^nR}\m^n\right)_n
\end{equation*}
as $K$-vector spaces. In particular, $A_1/K \cong \Soc(R/\ell R)_1$.
\end{lemma}

\begin{proof}
    Let $f\in R_n$. Since $\m^n=RR_n$, we have $fR_n\subseteq \ell^nR_n$ if and only if $f\m^n\subseteq\ell^nR$, that is, if and only if $f+\ell^n R \in \left(0:_{R/\ell^nR}\m^n\right)_n$. So the map $f/\ell^n \mapsto f+\ell^n R$ is a well-defined, surjective $K$-linear map from $A_n$ to $\left(0:_{R/\ell^nR}\m^n\right)_n$. Its kernel consists of $f/\ell^n$ with $f\in \ell^n R \cap R_n = K\ell^n$, which is $K\cdot 1$. 
\end{proof}

Next, we are going to give a description of $A_n/K$ in terms of the canonical module $\omega$. 
% Recall we have a surjection $S=K[x_0,\ldots,x_r]\twoheadrightarrow R$, so $\omega=\Ext^r_S(R,S(-r-1))$. 
We denote the graded Matlis dual by $(-)^{\vee}$, i.e., if $M$ is a graded $R$-module, then 
$(M^\vee)_j=(M_{-j})^* = \Hom_K(M_{-j}, K)$. For more details on the canonical module, we refer to \cite[Chapter~3]{BH}. 
\begin{remark}\label{rem:locDuality}
    Graded local duality gives $\uHom_R(\omega,\omega)=R$, $\uExt^1_R(\omega,\omega)=0$, and if $L$ is a finite-length graded module, then $\uExt^1_R(L,\omega)=L^\vee$.
\end{remark}

\begin{proposition}\label{thm:canonical}
There is a natural exact sequence
\begin{equation*}
 0\to K\to A_n
 \to(\omega/\m^n\omega)_0^*\to 0.
\end{equation*}
In particular,
\begin{equation*}
 (A_n/K)^*\cong(\omega/\m^n\omega)_0
 =\omega_0/(R_n\omega_{-n}).
\end{equation*}
\end{proposition}
\begin{proof}
Apply $\uHom_R(-,\omega)$ to $0\to \m^n\omega\to\omega\to \omega/\m^n\omega\to0$ and use \autoref{rem:locDuality} to obtain
\[
 0\to R\to \uHom_R(\m^n\omega,\omega)
 \to (\omega/\m^n\omega)^\vee\to 0.
\]
The kernel of $\m^n \otimes_R\omega\to \m^n\omega$ has finite length, since this map is an isomorphism away from $\m$. Thus, $\uHom_R(\m^n\omega,\omega)
 \cong\uHom_R(\m^n\otimes_R\omega,\omega)$ and using 
adjunction we obtain
\[
 \uHom_R(\m^n\otimes_R\omega,\omega)
 \cong\uHom_R(\m^n,\uHom(\omega,\omega))
 =\uHom_R(\m^n,R).
\]
A degree zero map $\m^n\to R$ lands in $\m^n$. Taking the degree zero part of the above short exact sequence thus gives
the required exact sequence. Finally $\m^n=R R_n$ gives
$(\m^n \omega)_0=R_n\omega_{-n}$.
\end{proof}

\begin{corollary}\label{cor:generator}
Let $g=\max\{i:(\omega/\m\omega)_i\ne0\}$ be the largest generator degree of $\omega$. If $0\le n\le-g$, then
$A_n=K$ and consequently $\m^n$ is indecomposable.
\end{corollary}
\begin{proof}
Choose homogeneous minimal generators $\eta_i$ of $\omega$ with degrees $q_i\le g$.
Every element of $\omega_0$ is a sum $\sum f_i\eta_i$ with
$f_i\in R_{-q_i}\subseteq\m^n$ when $n\le-g$. Thus $(\omega/\m^n\omega)_0=0$. It follows from \autoref{thm:canonical} that $A_n = K$. 
\end{proof}

Now we translate \autoref{cor:generator} in terms of the initial socle degree of $R$.

\begin{corollary}\label{cor:isocdeg}
     $A_n = K$ for all $n<\ins(R)$. 
\end{corollary}
\begin{proof}
It suffices to show that $1-\ins(R)=\max\{i:(\omega/\m \omega)_i \neq 0\}$. 
Let $C=R/\ell R$. Apply $\uHom_R(-,\omega)$ to the short exact sequence
    \[
    0 \to R(-1) \xrightarrow[]{\ell} R \to C \to 0
    \]
    and use \autoref{rem:locDuality} to obtain
    \[
    0 \to \omega \xrightarrow[]{\ell} \omega(1) \to C^\vee\to 0.
    \]
    It follows that 
$\omega_{C}\cong C^{\vee} \cong (\omega/\ell\omega)(1). 
$
Since
\[
\frac{\omega_{C}}{\m\omega_{C}} \cong (\Soc(\omega_{C}^\vee))^\vee = (\Soc(C))^\vee,
\]
we obtain
\[
\frac{\omega}{\m \omega}(1) \cong (\Soc(C))^\vee.
\]
Comparing degree $-j$ components, 
\begin{equation*}\label{eq:socle-gen}
 (\omega/\m\omega)_{1-j}\cong(\Soc(C)_j)^*.
\end{equation*}
The result follows.
\end{proof}
\begin{corollary}\label{cor:levelAn}
    Suppose $R/\ell R$ is level with socle degree $s$, i.e., $\Soc(R/\ell R)=(R/\ell R)_s$. Then, for $n \geq 0$, $A_n=K$ for $n<s$ and $A_n=T$ for $n\geq s$.
\end{corollary}
\begin{proof}
    For $n<s$, $A_n = K$ follows from \autoref{cor:isocdeg}. For $n\geq s$, note that $\reg R=s$, so we can apply \autoref{prop:AnVn}. 
\end{proof}
% \begin{lemma}
%     $\omega/\ell\omega\cong C^\vee(-1)$.
% \end{lemma}
% \begin{proof}
%     
% \end{proof}

\section{Points in Projective Space}\label{mainSec}

Throughout this section, let $\mathbb P^r = \mathbb P_K^r$ be the projective $r$-space over $K$ and $X=\{P_1,\ldots,P_N\}$ be a finite set of $K$-rational points in $\PP^r$. Let $(S,\mathfrak n)$ be as in \autoref{sec:tower} and $I_X$ be the homogeneous ideal of $X$, which is simply the intersection of $I_P$ for each $P\in X$. Let $R=S/I_X$ be the homogeneous coordinate ring of $X$ and $\m$ be its homogeneous maximal ideal. We assume there exists a linear form $\ell \in S_1$ nonzero at every point of $X$. Then, as in \autoref{sec:tower}, we may define $T$, $V_n$ and $A_n$ for $(R,\m)$. We write $\ins(X)$ for the initial socle degree of $R$. Let $H_X(n)=\dim_K R_n$ be the Hilbert function of $X$.

\subsection{Functions on $X$} 
Let $K^X$ be the algebra of functions $X\to K$, with pointwise addition and
multiplication. Let $\one$ denote the constant function taking the value $1$ at every point of $X$. For $B\subseteq X$, write $e_B$ for the function equal to $1$ on $B$ and
$0$ on $X\setminus B$, i.e., $e_B$ is the characteristic function of $B$.

For $n\geq 0$, define $\operatorname{ev}_{n}:R_n\longrightarrow K^X$ by 
\begin{equation*}\label{eq:ratio-evaluation}
 f\mapsto\left(P\mapsto\frac{f(P)}{\ell(P)^n}\right),
\end{equation*}
and let $V_n=\operatorname{im}(\operatorname{ev}_{n})$. Note that the ratio is well-defined on a projective point, and the resulting function depends only on the class of $f$ in $R_n$. Moreover, $\operatorname{ev}_n$ is injective by the definition of $I_X$.

The two identities $\operatorname{ev}_{n}(\ell f)=\operatorname{ev}_{n-1}(f)$ and $
 \operatorname{ev}_{m}(f)\operatorname{ev}_{n}(h)
 =\operatorname{ev}_{m+n}(fh)$
give
\begin{equation*}
 K\one=V_0\subseteq V_1\subseteq\cdots \subseteq K^X,
\end{equation*}
and $V_mV_n=V_{m+n}$.

\begin{lemma}\label{lem:R_nV_n}
    The map $f/\ell^n\mapsto\operatorname{ev}_{n}(f)$ identifies
$T=(R[\ell^{-1}])_0$ with $K^X$ as $K$-algebras. Under this identification, $\ell^{-n}R_n$ corresponds to $V_n$ for every $n\geq 0$.
\end{lemma}
\begin{proof}
    It is routine to check that the map is well-defined and injective. To prove surjectivity, we first fix $P\in X$. Now for every $P_i\in X\setminus\{P\}$, choose a linear form $L_i$ such that $L_i(P)/\ell(P)=1$ and $L_i(P_i)/\ell(P_i)=0$. Consider $h_P=\prod_{P_i \neq P}(L_i/\ell) \in T$. Then $h_P$ maps to $e_P$. Since $e_P$ form a $K$-basis of $K^X$, the map is surjective. 
\end{proof}

The following is well known, but we include a proof for the sake of completeness (see, for example, \cite[\S 2]{Rand}).

\begin{lemma}\label{lem:partition}
Every unital $K$-subalgebra $A\subseteq K^X$ consists of all functions constant
on the blocks of a unique partition $X=B_1\sqcup\cdots\sqcup B_t$.
More precisely,
\begin{equation}\label{eq:function-algebra}
 A=Ke_{B_1}\oplus\cdots\oplus Ke_{B_t}\cong K^t.
\end{equation}
The characteristic functions $e_{B_i}$ are the primitive idempotents of $A$.
\end{lemma}
\begin{proof}
Define an equivalence relation on $X$ by declaring $P\sim Q$ if $f(P)=f(Q)$ for every $f\in A$, and let $B_1,\ldots,B_t$
be the equivalence classes. Every element of $A$ is constant on each $B_i$.
We claim that $e_{B_i}$ is in $A$ for every $i$.

Choose $P_j\in B_j$. For $j\ne i$, non-equivalence gives
$f_{ij}\in A$ with $f_{ij}(P_i)\ne f_{ij}(P_j)$. Since $A$ is unital,
\[
 g_{ij}=
 \frac{f_{ij}-f_{ij}(P_j)\one}{f_{ij}(P_i)-f_{ij}(P_j)}\in A.
\]
This function is $1$ on $B_i$ and $0$ on $B_j$. Thus
\begin{equation*}
 e_{B_i}=\prod_{j\ne i}g_{ij}\in A.
\end{equation*}

Every blockwise constant function is a linear combination of the $e_{B_i}$.
It follows that $
A=Ke_{B_1}\oplus\cdots\oplus Ke_{B_t} \cong K^t$. 
The primitive idempotents of $A$ are exactly $e_{B_i}$, since the idempotents
of $K^t$ have coordinates $0$ or $1$.
Finally, the partition is recovered from $A$ by the relation $\sim$, proving
uniqueness.
\end{proof}

We also note down the following easy observation. 
\begin{lemma}\label{lemma:IndEval}
    Let $V \subseteq K^X$ be a $K$-vector subspace and $A=\St(V)$. Let $X=Y \sqcup Z$ be a partition of $X$. Then the following are equivalent.
    \begin{enumerate}
        \item $e_Y\in A$.
        \item $V=e_YV\oplus e_ZV$.
    \end{enumerate}
\end{lemma}
\begin{proof}
Suppose first that $e_Y\in A$. Since $e_Z=1-e_Y$,
both $e_Y$ and $e_Z$ preserve $V$. Since $e_Y e_Z =0$, we obtain
\[
V=e_YV\oplus e_ZV.
\]
Conversely, this decomposition implies $e_YV\subseteq V$,
so $e_Y\in A$.
\end{proof}

\begin{remark}
    We keep the above notation. If $X=B_1 \sqcup \cdots \sqcup B_t$ is the partition of $X$ obtained by applying \autoref{lem:partition} to $A$, then $V=\oplus_i e_{B_i}V$. 
\end{remark}
We now specialize to $A_n = \St(V_n)$. The following result clarifies how the decomposability of $\m^n$ influences the geometry of $X$ through $A_n$, as mentioned in the introduction. 
\begin{proposition}\label{prop:split}
    Let $n\geq 1$. The following are equivalent:
    \begin{enumerate}
        \item $\m^n$ is decomposable as an $R$-module.
        \item $A_n \neq K$. 
        \item There is a partition $X=Y\sqcup Z$ into nonempty subsets such that $e_Y\in A_n$.
    \item There is a partition $X=Y\sqcup Z$ into nonempty subsets such that
    $H_X(n)=H_Y(n)+H_Z(n)$.
    \item There is a partition $X=Y\sqcup Z$ into nonempty subsets such that
    $(I_Y)_n+(I_Z)_n=S_n$.
    \end{enumerate}
\end{proposition}
\begin{proof}
    By \autoref{lem:graded}, $\m^n$ is decomposable if and only if it is
decomposable as a graded $R$-module, and by \autoref{pro:mnDecomp} this happens if and
only if $A_n$ is not local. Since $A_n\subseteq K^X$ is of the form $K^t$ by
\autoref{lem:partition}, it is local if and only if $A_n=K$. This proves the equivalence of 
(1) and (2), and the equivalence of (2) and (3) follows from
\autoref{lem:partition}.

Now fix a partition $X=Y\sqcup Z$. For every $v\in V_n$ we have
$v=e_Yv+e_Zv$, so $V_n\subseteq e_YV_n\oplus e_ZV_n$. Since $e_YV_n \cong (S/I_Y)_n$, it follows that
\[
 H_X(n)=\dim_KV_n \leq H_Y(n)+H_Z(n),
\]
with equality if and only if $V_n=e_YV_n\oplus e_ZV_n$, that is, by
\autoref{lemma:IndEval}, if and only if $e_Y\in A_n$. This proves the equivalence of 
(3) and (4). Since $I_X=I_Y\cap I_Z$,
\begin{align*}
    \dim_K\bigl((I_Y)_n+(I_Z)_n\bigr)
 &=\dim_K(I_Y)_n+\dim_K(I_Z)_n-\dim_K(I_X)_n\\
 &=\dim_KS_n-H_Y(n)-H_Z(n)+H_X(n),
\end{align*}
which gives (4) $\iff$ (5).
\end{proof}
\subsection{Split partitions}
Recall that $X$ is said to be a \emph{nondegenerate} set if $X$ does not lie on any hyperplane. For a collection of linear subspaces $\mathcal U =\{U_1,\ldots, U_k\}$, let $\langle \mathcal{U} \rangle \subseteq \mathbb P^r$ denote the linear span of their union. 
\begin{definition}[{\cite[Definition 2.2]{LU}}]
    We say $\mathcal{U}$ is \emph{skew} if $U_i \cap U_j = \emptyset$ for all $i\neq j$ and it is \emph{split} if $\dim \langle \mathcal{U} \rangle = \left(\sum_i \dim U_i\right) + k -1$. Here we allow $U_i$ to have dimension zero. 
\end{definition}
\begin{definition}
A partition $X=Y_1\sqcup\cdots\sqcup Y_k$ is \emph{split} if the collection
$\{\langle Y_1\rangle,\ldots,\langle Y_k\rangle\}$ is split.
\end{definition}

\begin{theorem}\label{thm:linear-cover}
Let $X \subseteq \mathbb P^r$ be a nondegenerate finite set of points and $t=\dim_K\Soc(R/\ell R)_1$. Then there is a unique finest
split partition
\[
X=X_1\sqcup\cdots\sqcup X_{t+1}.
\]
More precisely, a partition of $X$ is split if and only if it is a coarsening of $\{X_i\}$. 
\end{theorem}
\begin{proof}
By \autoref{l:AnModK}, $A_1/K\one \cong \Soc(R/\ell R)_1$, so $\dim_K A_1=t+1$. 
\autoref{lem:partition} and \autoref{lemma:IndEval} applied to $A_1$ give $X=X_1\sqcup\cdots\sqcup X_{t+1}$, $A_1=\oplus_{i}Ke_{X_i}$ and 
$V_1=\oplus_{i}e_{X_i}V_1$. Let $q_i=\dim_K e_{X_i}V_1$. Choose a basis of each summand and lift it through
$R_1\xrightarrow{\sim}V_1$ to linear forms
$f_{i,1},\ldots,f_{i,q_i}$. Since $X$ is nondegenerate, all these forms together are a basis of
$R_1=S_1$. Thus $\sum_i q_i = r+1$, and the $f_{i,a}$ are projective coordinates on $\PP^r$.

Let $H_i = V(f_{j,a}: j\neq i)$. Since $f_{j,a}$ are linearly independent forms, $H_i$ is a linear subspace of dimension $r-\sum_{j\neq i}q_j=r-(r+1-q_i)=q_i-1$. Let $P\in X_i$ and $j\ne i$. Since $\operatorname{ev}_1(f_{j,a}) \in e_{X_j}V_1$ for $1 \leq a \leq q_j$, we have
$f_{j,a}(P)/\ell(P)=0$, and hence $f_{j,a}(P)=0$.
Thus $X_i \subseteq H_i$ and $\dim \langle X_i \rangle \leq q_i-1$.

Now if $\langle X_i \rangle \neq H_i$, then there is a nonzero linear form $f=\sum_{a=1}^{q_i}c_a f_{i,a}$ which vanishes on $X_i$. As $\operatorname{ev}_1(f)\in e_{X_i}V_1$, it also vanishes on $X_j$ for $j\neq i$. Then $f$ vanishes on all of $X$, so $f\in I_X$; however, this is impossible since $X$ is nondegenerate. Hence $\dim \langle X_i \rangle = q_i-1$, and $$\sum_{i=1}^{t+1}\dim \langle X_i \rangle= \sum_{i=1}^{t+1} (q_i - 1) = (r+1) -(t+1) = r-t.$$
Since $X$ is nondegenerate, we conclude $\{X_i\}$ is split.

Now let $X=Y_1\sqcup\cdots\sqcup Y_s$ be a split partition. Let $W_i\subseteq K^{r+1}$ be the linear subspace spanned by the coordinate vectors of the points of $Y_i$, so that $\langle Y_i\rangle = \mathbb P(W_i)$. Since the partition is split and $X$ is nondegenerate, $$K^{r+1}=\bigoplus_{i=1}^s W_i.$$ 
Choose a basis $g_{i,1},\ldots,g_{i,m_i}$ of the linear forms vanishing on $\oplus_{j\neq i} W_j$. Together these form a basis of $S_1$, and each $g_{i,a}$ vanishes outside $Y_i$. Every $f\in R_1$ can then be written as $f=f_1+\cdots+f_s$, where each $f_i$ is a linear combination of $g_{i,1},\ldots,g_{i,m_i}$. Since $f_i$ agrees with $f$ on $Y_i$ and vanishes outside $Y_i$, we have
\[
e_{Y_i}\operatorname{ev}_1(f)=\operatorname{ev}_1(f_i)\in V_1.
\]
Thus $e_{Y_i}\in A_1$ for every $i$. Then by \autoref{lem:partition}, each $e_{Y_i}$ is constant on each block $X_j$, so each $Y_i$ is a union of some of the $X_j$.
\end{proof}

\begin{example}\label{eg:allbutone}
    Let $X$ be a nondegenerate finite set of points in $\mathbb P^2$. Suppose $\dim_K\Soc(R/\ell R)_1 = 1$ and let $X= X_1 \sqcup X_2$ be the partition given by \autoref{thm:linear-cover}. Since $\dim \langle X_1 \rangle + \dim \langle X_2 \rangle=1$, after relabeling, we must have $\dim \langle X_1 \rangle =1 $ and $\dim \langle X_2 \rangle=0$. Thus, $X_1$ spans a line $L$ and $X_2$ must be a singleton point $P\notin L$. Moreover, $X_1$ must contain at least three points, because otherwise $X$ would admit a finer split partition contradicting \autoref{thm:linear-cover}.
\end{example}

As a consequence of \autoref{thm:linear-cover}, we now recover \cite[Propositions~1.2~and~1.5]{Quadrics} and \cite[Propositions~5.2~and~5.5]{EPGaleTransform} (also see \cite[Theorem~8.18]{eisenbud2006geometry}).

\begin{corollary}\label{cor:two-spaces}
Let $X \subseteq \mathbb P^r$ be a nondegenerate finite set of points. Then $\ins(X)=1$ if and only if
there exist two nonempty disjoint linear subspaces $U,V\subseteq\PP^r$ such that $\dim U+\dim V=r-1$ and $X\subseteq U\cup V$. 
\end{corollary}

\begin{proof}
Suppose $t=\dim_K\Soc(R/\ell R)_1>0$ and let $X=X_1\sqcup \cdots \sqcup X_{t+1}$ be the partition given by \autoref{thm:linear-cover}. Group these $t+1 \geq 2$ blocks into two nonempty
collections $Y$ and $Z$, and let $U$ and $V$ be their respective spans. The partition $X=Y\sqcup Z$ is split by \autoref{thm:linear-cover}. Thus $U$ and $V$ are disjoint, and $\dim U+V = r-1$. 

Conversely, suppose $X \subseteq U \cup V$ with $U,V$ disjoint. Since $X$
is nondegenerate, both $X\cap U$ and $X\cap V$ are nonempty and the partition $X=(X\cap U)\sqcup(X\cap V)$ is split. By \autoref{thm:linear-cover}, it is a coarsening of $\{X_i\}$. Hence $\{X_i\}$ has at least two blocks, so $t\geq 1$, i.e., $\Soc(R/\ell R)_1 \neq 0$. 
\end{proof}

\subsection{Bounds on Hilbert functions}\label{3.3}
We recall Kneser's theorem for coordinatewise multiplication in a vector space. For the definition of for the stabilizing algebra $\St()$, see the start of \autoref{sec:tower}.

\begin{theorem}[{\cite[Theorem~3.3]{MZ}}]\label{thm:kneser}
Let $K$ be any field and let $U,V\subseteq K^n$ be nonzero subspaces. Then
\[
  \dim_K UV\geq \dim_K U+\dim_K V-\dim_K\St(UV).
\]
\end{theorem}
Applying Kneser's theorem to $V_n$ gives us the following.

\begin{theorem}\label{thm:Hilb}
    For all $m,n\geq 0$, 
    \[
    H_X(m+n) \geq H_X(m) + H_X(n) - \dim_K A_{m+n}.
    \]
    In particular, if $m+n<\ins(X)$, then 
    \[
    H_X(m+n) \geq H_X(m) + H_X(n) - 1.
    \]
\end{theorem}
\begin{proof}
    By \autoref{lem:R_nV_n}, $H_X(n) = \dim_K V_n$. We apply Kneser's theorem to the subspaces $V_m,V_n \subseteq K^X$:
    \[
    \dim_K(V_mV_n)\geq\dim_K V_m+\dim_K V_n-\dim_K \St(V_mV_n).
\] Since $V_mV_n=V_{m+n}$ and $\St(V_{m+n})=A_{m+n}$, the first inequality follows. The last statement is true by \autoref{cor:isocdeg}. 
\end{proof}

\begin{corollary}\label{cor:hilbgrowth} Assume $X$ is nondegenerate. Then
\[
    H_X(n)-H_X(n-1)\geq r
\]
for every
$1\leq n<\ins(X)$. Consequently, $H_X(n)\geq nr+1$
for every $0\leq n<\ins(X)$.
\end{corollary}
\begin{proof}
    Since $X$ is nondegenerate, $H_X(1)=r+1$, so for $1 \leq n <\ins(X)$, by \autoref{thm:Hilb}, we have
    \[
    H_X(n) \geq H_X(1)+ H_X(n-1)-1= r+1+H_X(n-1)-1=r+H_X(n-1).
    \]
    The second inequality follows by induction. 
\end{proof}
% Let $\deg X$ denote the degree of $X$, i.e., the number of points in $X$. 
\begin{corollary}
    Assume $X$ is nondegenerate. If $X$ is level with socle degree $s$, then
    \[
    H_X(m+n) \geq \min\{|X|, H_X(m)+H_X(n)-1\}.
    \]
    In particular,
    \[
    H_X(n) \geq \min\{ |X|, nr+1\}. 
    \]
\end{corollary}
\begin{proof}
    If $m+n<s$, then $A_{m+n}=K$ by \autoref{cor:levelAn}. If $m+n\geq s$, then $H_X(m+n) =|X|$ since $s=\reg R$ \cite[Corollary 4.8]{eisenbud2006geometry}. 
\end{proof}
\begin{theorem}\label{thm:isoclebound}
Let $X$ be a nondegenerate finite set of $K$-rational points in $\mathbb P^r$. Then
\[
    \ins(X)<\frac{|X|-1}{r}+1.    
\]
\end{theorem}

\begin{proof}
Let $s=\ins(X)$. It suffices to prove that \[
    |X|\geq r(s-1)+2.
\]
Let $(h_0,\ldots,h_p)$ be the $h$-vector of $R$ \cite[Chapter 4]{BH}. Clearly, $h_0=1$, $h_s\geq 1$ and $h_n=H_X(n)-H_X(n-1)\geq r$ for $1\leq n <s$, by \autoref{cor:hilbgrowth}. Thus,
\[
 |X| = \sum_i h_i \geq 1 + (s-1)r + 1 = r(s-1)+2.
\]
\end{proof}
\begin{remark}
    \autoref{thm:isoclebound} does not hold for an arbitrary one-dimensional standard graded Cohen-Macaulay $K$-algebra $R$ with $|X|$, $r$ and $\ins(X)$ replaced by the multiplicity $e(R)$, the embedding codimension of $R$, and the initial socle degree of $R/\ell R$. For example, let $D$ be Stanley's zero-dimensional standard graded Gorenstein algebra with $h$-vector $(1,13,12,13,1)$ \cite[Example 4.3]{stanley1978hilbert} and let $R=D[z]$. Then $R$ is a one-dimensional standard graded Gorenstein $K$-algebra with $e(R)=40$ and embedding codimension $13$, and the initial socle degree of $R/zR=D$ is $4$. But $4=(40-1)/13+1$, so the inequality fails. This shows that Kneser's theorem for $K^X$ is a key ingredient of \autoref{thm:isoclebound}. 
\end{remark}
\begin{corollary}\label{equal_gor}
    Let $X$ be a nondegenerate finite set of $K$-rational points in $\mathbb P^r$ and $s= \ins(X)$. If $|X|=r(s-1)+2$, then $X$ is arithmetically Gorenstein, i.e., $R$ is Gorenstein.
\end{corollary}
\begin{proof}
    If $|X|=r(s-1)+2$, then the $h$-vector is precisely $(1, r, r, \ldots, r, 1)$. Since $s=\reg R$ and $\dim_K \Soc(R/\ell R)=1$, $X$ is arithmetically Gorenstein. 
\end{proof}
\subsection{The Cayley-Bacharach property}\label{3.4}
Our next goal is to establish the Levinson-Ullery conjecture \cite{LU}.
Recall that $X$ is said to be $\CB(q)$ if every hypersurface of degree $q$ which contains all but one point of $X$ also contains the last point. 
\begin{lemma}\label{lem:cb}
$X$ satisfies $\CB(q)$ if and only if $e_P\notin V_q$ for every $P\in X$.
\end{lemma}

\begin{proof}
Since $\ell$ does not vanish on $X$, a form $f$ of degree $q$ and the function
$\operatorname{ev}_q(f)$ vanish at the same points of $X$. So $f$ vanishes on
$X\setminus\{P\}$ but not at $P$ if and only if $\operatorname{ev}_q(f)\in K^{\times}e_P$.
\end{proof}

\begin{lemma}\label{lem:basic}
For $Y\subseteq X$, the restriction $V_1|_Y=\{v|_Y: v\in V_1\}\subseteq K^Y$ has dimension
  $\dim\langle Y\rangle+1$.
\end{lemma}

\begin{proof}
 $V_1|_Y$ is the image of the map
$f\mapsto\bigl(f(P)/\ell(P)\bigr)_{P\in Y}$ on $R_1$. Its kernel consists of the linear
forms vanishing on $Y$, equivalently on $\langle Y\rangle$, and these have codimension
$\dim\langle Y\rangle+1$ in $R_1$.
\end{proof}

From now on fix $q\geq 1$ and let $A_q=\St(V_q)$, and let $X =B_1\sqcup \cdots \sqcup B_t$ be the partition obtained by applying \autoref{lem:partition} to $A_q$. 
\begin{lemma}\label{lem:blockcb}
Restriction maps $e_{B_i}V_q$ isomorphically onto $V_q|_{B_i}$. If $X$ satisfies
$\CB(q)$, then each block $B_i$ satisfies $\CB(q)$.
\end{lemma}

\begin{proof}
The map is onto because $v|_{B_i}=(e_{B_i}v)|_{B_i}$ for $v\in V_q$, and one-to-one
because the elements of $e_{B_i}V_q$ vanish off $B_i$.

Suppose $P\in B_i$ has a separator of degree $q$ on $B_i$, i.e., there exists a form $f$ of degree $q$ such that $f(P)\neq 0$ but $f(Q)=0$ for all $Q\in B_i\setminus\{P\}$. By \autoref{lem:cb} applied
to $B_i$, $c\,e_P|_{B_i}\in V_q|_{B_i}$ for some $c\ne0$. Its extension by zero is
$c\,e_P\in K^X$, so $c\,e_P\in e_{B_i}V_q\subseteq V_q$, where the inclusion holds
because $e_{B_i}\in A_q$. This contradicts \autoref{lem:cb} for $X$.
\end{proof}

\begin{lemma}\label{cor:power}
Let $C\subseteq K^n$ be a nonzero subspace, and $q\ge1$. Then
\[
  \dim_K C^q\;\ge\;q\dim_K C-(q-1)\dim_K\St(C^q).
\]
\end{lemma}

\begin{proof}
For $1\le j\leq q$, we have $\St(C^j)\subseteq\St(C^q)$. \autoref{thm:kneser} applied to $C^j=C^{j-1}C$
therefore gives $\dim_K C^j\ge\dim_K C^{j-1}+\dim_K C-\dim_K\St(C^q)$ for $2\le j\le q$. Adding these inequalities gives us the required inequality.
\end{proof}

\begin{theorem}\label{thm:main}
Suppose $X$ satisfies $\CB(q)$. Let $A_q$ and $B_i$ be as above. Then
\begin{enumerate}
\item $|B_i|\ge2$ for every $i$;
\item $|X|\ge q(\sum_i \dim \langle B_i\rangle)+2t$.
\end{enumerate}
\end{theorem}

\begin{proof}
By \autoref{lem:blockcb}, $B_i$ satisfies $\CB(q)$, so by \autoref{lem:cb} applied
to $B_i$, the space $V_q|_{B_i}$ contains no $e_P|_{B_i}$ and is a proper subspace of
$K^{B_i}$. It contains $\one|_{B_i}$, since $\one\in V_q$. Hence
$1\le\dim_K V_q|_{B_i}\le|B_i|-1$, which gives (1). 

As
$V_q=\bigoplus_i e_{B_i}V_q$ and $e_{B_i}V_q\cong V_q|_{B_i}$ by
\autoref{lem:blockcb},
\begin{equation}\label{eq:upper}
  \dim_K V_q=\sum_{i=1}^{t}\dim_K V_q|_{B_i}\le|X|-t.
\end{equation}
Now let $C=A_qV_1=\bigoplus_i e_{B_i}V_1$. Restriction to $B_i$ maps $e_{B_i}V_1$
isomorphically onto $V_1|_{B_i}$, so \autoref{lem:basic} gives
$$\dim_K C=\sum_i(\dim \langle B_i \rangle +1)=\left(\sum_i\dim \langle B_i \rangle\right)+t.$$ Note that $C^j=A_qV_j$. In particular, $C^q=A_qV_q=V_q$. Since $\dim_K\St(C^q)=\dim_K A_q=t$, \autoref{cor:power} gives
\begin{equation}\label{eq:lower}
  \dim_K V_q \ge\;q(\dim_K C)-(q-1)\dim_K A_q = q\left(\sum_i\dim \langle B_i \rangle\right)+t.
\end{equation}
Combining \autoref{eq:upper} and \autoref{eq:lower} proves (2).
\end{proof}

A \emph{plane configuration of dimension $d$} is a union of positive-dimensional linear subspaces $U_1,\ldots, U_k\subseteq\PP^r$ with
$\sum_i\dim U_i = d$ \cite{LU}. We now prove a beautiful conjecture by Levinson-Ullery. 

\begin{corollary}\label{cor:LU}
If $X$ satisfies $\CB(q)$ and $|X|\le(d+1)q+1$, then $X$ lies
on a plane configuration of dimension at most $d$, namely the union of the distinct
spaces among $\langle B_1\rangle,\dots,\langle B_t\rangle$.
\end{corollary}

\begin{proof}
By \autoref{thm:main} (2), we get 
$$q\left(\sum_i \dim\langle B_i\rangle\right)\le(d+1)q+1-2t<(d+1)q,$$ so $\sum_i \dim \langle B_i \rangle \le d$.
By \autoref{thm:main} (1), every $\langle B_i\rangle$ is positive-dimensional, and
these spaces cover $X$.
\end{proof}
The following result is essentially a restatement of \autoref{thm:isoclebound}. 
\begin{corollary}
Let $q<\ins(X)$. If $|X|\le(d+1)q+1$, then $X$ lies on a $d$-plane. 
\end{corollary}
\begin{proof}
    Since $q<\ins(X)$, $A_q=K$ by \autoref{cor:isocdeg}. If we can show that $X$ satisfies $\CB(q)$, then we are done by \autoref{cor:LU}. Without loss of generality, we may assume $|X| \geq 2$. Suppose $X$ is not $\CB(q)$. Then $e_P\in V_q$ for some $P\in X$ by \autoref{lem:cb}. For every $v\in V_q$, \[
    e_Pv = v(P)e_P\in K e_P \subseteq V_q,
    \]
    so $e_P\in A_q$. But $e_P\notin K \one$, which contradicts $A_q=K$.   
\end{proof}
The above proof shows that if $|X|\geq 2$, then $A_q=K$ implies $X$ satisfies $\CB(q)$. We now show that the converse is true in $\mathbb P^2$. We begin with a preliminary lemma. Let $\alpha(X)=\min\{j: (I_X)_j \neq 0\}$ be the initial degree of $I_X$ and $h_i = H_X(i)-H_X(i-1)$ (when we need to specify the set, we write $h_i(X)$). 
\begin{lemma}\label{lem:growthplane}
Let $X\subseteq\PP^2$ be a nonempty finite set satisfying $\CB(q)$. Then $h_i=i+1$ for $i<\alpha(X)$ and
$h_i\ge\min\{\alpha(X),q+1-i\}$ for $\alpha(X)\le i\le q$.
\end{lemma}
\begin{proof}
It is well known that $h_i = i+1$ for $i<\alpha(X)$ and $h_i$ is nonincreasing from $\alpha(X)-1$ on (see, for example, \cite[Proposition~2.7]{CookNagel}). By \autoref{lem:cb},
$H_X(q)<|X|$, so $h_t\ne0$ for some $t\ge q+1$, and in particular $h_q\ge1$.

Suppose $h_i=h_{i+1}=c$ for some $\alpha(X)\le i\le q$ and $0<c<\alpha(X)$. By  Davis's theorem \cite{Davis} (also see \cite[Theorem~2.15]{AC}), there is a subset $Y\subseteq X$ lying on a curve of
degree $c$ such that $H_Y(j)-H_Y(j-1)=h_j$ for all $j\ge i$. The set $Z=X\setminus Y$ is
nonempty, since otherwise $X$ would lie on a curve of degree $c<\alpha(X)$. The
difference $H_X(j)-H_{Y}(j)$ is constant for $j\ge i-1$ and equals
$|X|-|Y|=|Z|$ for $j\gg0$; hence $H_X(i-1)-H_{Y}(i-1)=|Z|$. 

Evaluation at the points of $Z$ induces an injective map $(I_{Y})_{i-1}/(I_X)_{i-1}\to K^Z$. Since the dimension of $(I_{Y})_{i-1}/(I_X)_{i-1}$ is $H_X(i-1)-H_{Y}(i-1)=|Z|$, it is a bijection. Thus every
$P\in Z$ has a separator of degree $i-1<q$, contradicting $\CB(q)$.

Hence the values of $h_i$ smaller than $\alpha(X)$ decrease strictly up to degree $q$,
and so $h_i\ge h_q+(q-i)\ge q+1-i$ whenever $h_i<\alpha(X)$.
\end{proof}
\begin{theorem}\label{thm:plane}
    Let $X\subseteq \PP^2$ be a finite set of $K$-rational points with $|X|\geq 2$. Then $X$ satisfies $\CB(q)$ if and only if $A_q=K$. 
\end{theorem}
\begin{proof}
Suppose $X$ satisfies $\CB(q)$ but $A_q\neq K$. By \autoref{prop:split}, there is a partition $X=Y\sqcup Z$ into nonempty subsets such that $(I_Y)_q+(I_Z)_q=S_q$. The proof of \autoref{lem:blockcb} shows that both $Y$ and $Z$ satisfy $\CB(q)$. Assume $a=\alpha(Y)\leq \alpha(Z)$. Then $a\leq q$, since otherwise $(I_Z)_q=S_q$.  

Let $F\in(I_{Y})_a$ be a nonzero form. Since $(I_Y)_q+(I_Z)_q=S_q$, the space $(I_{Y})_q/FS_{q-a}$
surjects onto $S_q/(I_{Z},F)_q$. Note that
\begin{align*}
    \dim_K \frac{(I_{Y})_q}{FS_{q-a}} &= \dim_K S_q - \dim_K S_{q-a}-H_Y(q)\\
    &= \dim_K S_q - \dim_K S_{q-a} - \sum_{i=0}^q h_i(Y)\\
    &=  \binom{q+2}{2}-\binom{q-a+2}{2}- \binom{a+1}{2} - \sum_{i=a}^q h_i(Y)\\
    &=a(q-a+1)-\sum_{i=a}^q h_i(Y)=\sum_{i=a}^q(a-h_i(Y)).
\end{align*}
By \autoref{lem:growthplane},
\begin{align*}
    \sum_{i=a}^q(a-h_i(Y)) &\leq \sum_{i=a}^q \max\{0, i-(q+1-a)\}\\
    &\leq 1+ 2+ \cdots+ (a-1)=\binom{a}{2}.
\end{align*}
Now
\begin{align*}
    \dim_K\frac{S_q}{(I_{Z},F)_q} \geq H_Z(q) - H_Z(q-a) = \sum_{i=q+1-a}^qh_i(Z).
\end{align*}
For $q+1-a \leq i \leq q$, if $i < a $, then $h_i(Z)=i+1$. If $i\geq a$, then either $i\geq \alpha(Z)$, in which case \autoref{lem:growthplane} gives $h_i(Z)\geq q+1-i$, or else $a\leq i < \alpha(Z)$, in which case $h_i(Z)=i+1 \geq q+1-i$, since $2i \geq (q+1-a)+a$. Thus
\begin{align*}
    \sum_{i=q+1-a}^qh_i(Z) &\geq \sum_{i=q+1-a}^{a-1} (i+1) + \sum_{i=\max\{a,\,q+1-a\}}^q(q+1-i)\\
    &=1+2+\cdots+a=\binom{a+1}{2}.
\end{align*}
Combining, we obtain
\begin{align*}
    \binom a2\ge\dim_K\frac{(I_{Y})_q}{FS_{q-a}}\ge\dim_K\frac{S_q}{(I_{Z},F)_q}\ge\binom{a+1}2,
\end{align*} a contradiction. 
\end{proof}
The following reformulation can be seen as a generalization of \autoref{eg:allbutone}. 
\begin{corollary}\label{cor:plane-cover}
Let $X\subseteq\PP^2$ be a finite set of $K$-rational points. Then $A_q\ne K$ if and only if $X\subseteq V(F)\cup\{P\}$ for some $P\in X$
and some form $F$ of degree $q$ with $F(P)\ne0$.
\end{corollary}

\begin{proof}
By \autoref{thm:plane}, $A_q\ne K$ if and only if $X$ does not satisfy $\CB(q)$, that
is, some $P\in X$ admits a form $F$ of degree $q$ vanishing on $X\setminus\{P\}$ with
$F(P)\ne0$.
\end{proof}
\section*{Acknowledgments}\label{acknow}
H. Dao acknowledges partial support from the Simons Foundation via grant MP-TSM-00002378B. Both authors thank David Eisenbud and Bend Lund for many helpful and encouraging conversations. H. Dao thanks the Vietnam Institute for Advanced Study in Mathematics (VIASM, Hanoi, Vietnam) and the Institute for Basic Science (IBS, Daejeon, Republic of Korea) for their hospitality and excellent working conditions during Summer 2024 and 2026, when some of the work on the project were done.

The authors used AI tools at various points to explore the literature.  In particular, Kneser's theorem and Davis's theorem were suggested by ChatGPT. It would have taken us much longer to find such results without AI.  

See the paragraph after \autoref{introThm} for more details on how the main ideas in this paper were developed and influenced by various sources.

\bibliographystyle{amsalpha}
\bibliography{ref}
\end{document}